\documentclass[11pt,letterpaper]{article}
\usepackage[margin=1in]{geometry}
\usepackage{amsmath,amssymb,amsthm,booktabs}
\usepackage[hidelinks]{hyperref}
\newtheorem{theorem}{Theorem}[section]
\newtheorem{lemma}[theorem]{Lemma}
\newtheorem{prop}[theorem]{Proposition}
\newtheorem{cor}[theorem]{Corollary}
\newcommand{\eps}{\varepsilon}
\newcommand{\Z}{\mathbb Z}
\newcommand{\Sval}{S(3;2,2,k)}
\hypersetup{pdftitle={Exact values and extremal colorings for S(3;2,2,k)},pdfauthor={Tanbir Ahmed, Luis Boza, M. Pastora Revuelta}}
\title{Exact values and extremal colorings for the three-color\\
off-diagonal generalized Schur numbers $\Sval$}
\author{Tanbir Ahmed$^1$\qquad Luis Boza$^2$\qquad M. Pastora Revuelta$^2$\\[5pt]
\small $^1$School of Computer Science, University of Windsor, Canada\\
\small $^2$Departamento de Matem\'atica Aplicada I, Universidad de Sevilla, Spain\\
\small \texttt{tanbir@gmail.com}\qquad \texttt{boza@us.es}\qquad \texttt{pastora@us.es}\\
\small Corresponding author: M. Pastora Revuelta}
\date{}
\begin{document}
\maketitle
\begin{abstract}
We determine the least $N$ for which every partition of $[N]$ into
red, blue and green classes contains a red or blue solution of $x+y=z$
or a green solution of $x_1+\cdots+x_k=t$. For $k\ge2$ this number is
$9k-4$ if $k\not\equiv1\pmod5$ and $9k-5$ otherwise.
We classify and count all extremal colorings. For $k\ge3$ with
$k\not\equiv1\pmod5$ their number is $2\cdot3^{k-1}$. For $k=5m+1$
there is a family modulo $5$ and, precisely when $m$ is odd, a second
family modulo $4$.

Restricting the green equation to $x+jy+(k-1-j)z=t$ with
$j\in\{1,3\}$ and $j\le k-1$ preserves both the threshold and the
extremal colorings. For $k\ge3$, among tests given by partitions
of $k$ into at most three parts, every family preserving either
the threshold or the extremal colorings must contain $(k-2,1,1)$.
Under this restriction the minimum number of tests for either purpose is two for
$k\bmod11\in\{6,7,8,9\}$. The proof combines computer-assisted
classification on finite sets of affine forms with induction on the
distance from a multiple of $k-1$.
\end{abstract}

\section{Introduction}

For integers $a\le b$, let $[a,b]=\{a,a+1,\ldots,b\}$ and, for $b\ge1$,
write $[b]=[1,b]$. Given integers $r\ge2$ and $k_1,\ldots,k_r\ge2$,
the \emph{off-diagonal generalized Schur number} $S(r;k_1,\ldots,k_r)$
is the least positive integer $N$ such that, for every coloring
$\Delta\colon [N]\longrightarrow[r]$, there are an index $j\in[r]$ and
integers $x_1,\ldots,x_{k_j+1}$ of color $j$ satisfying
\[
                 x_1+\cdots+x_{k_j}=x_{k_j+1}.
\]
The integers need not be distinct. We call a set $A$ \emph{$k$-sum-free}
if no sum of $k$ elements of $A$ belongs to $A$. For $k=2$ we simply
say that $A$ is sum-free.

Robertson and Schaal~\cite{RS} determined the two-color off-diagonal
numbers. For three colors, Boza, Mar\'in, Revuelta and Sanz~\cite{B}
proved that $S(3;k,k,k)=k^3+2k^2-2$ for $k\ge3$. We consider the
case in which two of the three equations are Schur's equation.
Thus we seek the largest $N$ for which there is a partition
\[
        [N]=R\sqcup B\sqcup G
\]
with $R$ and $B$ sum-free and $G$ $k$-sum-free. We call such a coloring
\emph{valid}. It is \emph{extremal} if $N=\Sval-1$. The colors red,
blue and green are labeled, and a color class may be empty.

Ahmed and Schaal~\cite{AS} obtained the values $23,32,41,49$ for
$k=3,4,5,6$, respectively. In their notation the parameters count
all the variables, so that our $(2,2,k)$ corresponds to $(3,3,k+1)$.
A general lower bound conjectured there and proved by Song and
Mao~\cite{SM} gives $\Sval>5k+4$ for $k>2$. In a computational note, Arevalo~\cite[Sections 5--6]{A} reports
the values through $k=10$. Conjecture~A of that note predicts
$9v-13$ for the parameters $(3,3,v)$ with $v\ge4$, $v\ne7$.
With $v=k+1$, the first counterexample is $k=11$. Theorem~\ref{value} gives $94$, whereas the conjecture predicts $95$.

\begin{theorem}\label{value}
For every integer $k\ge2$,
\[
 \Sval=\begin{cases}
 9k-4,&\text{if } k\not\equiv1\pmod5,\\
 9k-5,&\text{if } k\equiv1\pmod5.
 \end{cases}
\]
\end{theorem}

The structure of the extremal colorings can vary within a single residue class modulo~$5$. Ahmed and Schaal~\cite[Theorem 2.4]{AS}
found $846$ extremal colorings of $[48]$ for $k=6$. Of these, $648$
have least green element $5$ and $198$ have least green element $4$.
For $k=11$ every extremal coloring has least green element $5$.
The distinction persists for all $k\equiv1\pmod5$.

Throughout the paper let
\[
 u=k-1,\qquad \eps=\begin{cases}0,&5\nmid u,\\1,&5\mid u,\end{cases}
 \qquad N_k=9u+4-\eps.
\]
We shall classify the valid colorings of $[N_k]$ before proving that
none extends to $[N_k+1]$. Denote their number by $\mathcal E(k)$.

\begin{theorem}\label{count}
Let $k\ge2$ and put $d=\lfloor(u+3)/8\rfloor$. Then
\[
\mathcal E(k)=\begin{cases}
18 & k=2,\\
2\cdot3^u & k\ge3,\ 5\nmid u,\\
8\cdot3^{u-1} & 10\mid u,\\
8\cdot3^{u-1}+(u+3-2d)2^u+2^d(2^{d+1}-1)&u\equiv5\pmod{10}.
\end{cases}
\]
For $k\ge3$ and $5\nmid u$, up to an interchange of red and blue, the
coloring is prescribed outside the progression
$\{2u+5i:1\le i\le u\}$, on which the colors may be chosen independently.
For $5\mid u$ the term $8\cdot3^{u-1}$ counts precisely the colorings
with least green element $5$. The remaining colorings have least green
element $4$.
\end{theorem}

Theorems~\ref{classification} and~\ref{exceptioncount} give the color
classes explicitly. We shall prove a stronger assertion concerning
the equation in green. Consider the equations
\begin{equation}\label{pat}
 x+jy+(k-1-j)z=t,\qquad j\in\{1,3\},\quad j\le k-1.
\end{equation}
A variable with coefficient zero is omitted. We call a coloring \emph{admissible} if $R$ and $B$ are sum-free and no equation in
\eqref{pat} has a solution in $G$. Write $T(k)$ for the least length
at which such a coloring is impossible. Thus $\Sval\le T(k)$.

\begin{theorem}\label{main}
For every $k\ge2$, $T(k)=\Sval$. Moreover, every admissible
coloring of $[N_k]$ is valid.
\end{theorem}

For example, when $k=11$ it suffices to exclude in green the solutions
of $x+y+9z=t$ and $x+3y+7z=t$. The assertion about $[93]$ is stronger
than the equality of the two thresholds at $94$.

More generally, a partition $\lambda=(\lambda_1,\ldots,\lambda_s)$
of $k$ specifies the test
\[
                    \lambda_1x_1+\cdots+\lambda_sx_s=t
\]
in green. Again the variables need not be distinct. A family of such
partitions is \emph{sufficient} if every coloring of $[\Sval]$ with
$R$ and $B$ sum-free admits a green solution to at least one of its
tests. We say that the family \emph{preserves the extremal colorings}
if the colorings of $[N_k]$ with $R$ and $B$ sum-free that pass all
its tests are exactly the valid colorings of $[N_k]$. Here passing a
test means that its equation has no green solution. We allow the family
to depend on $k$.

\begin{theorem}\label{sharp}
Let $k\ge3$ and let $\mathcal F$ be a family of partitions of $k$.
Suppose that $\mathcal F$ is sufficient or that it preserves the
extremal colorings. Then the following assertions hold.
\begin{enumerate}
\item Some partition in $\mathcal F$ has at least two parts equal to $1$.
\item If $k\bmod11\in\{8,9\}$, some partition in $\mathcal F$ has
largest part at most $k-4$.
\end{enumerate}
If every partition has at most three parts, then
$(k-2,1,1)\in\mathcal F$. Under this restriction the minimum number of
tests for either purpose is one for $3\le k\le5$ and two whenever
$k\bmod11\in\{6,7,8,9\}$.
\end{theorem}

For $k=2$ the first assertion holds with the necessary partition
$(1,1)$. In particular, for $k\ge3$ even the family of \emph{all}
partitions with at most two parts fails for both purposes. The second
assertion places no restriction on the number of parts. On the two
progressions in question it rules out any family in which every test
requires at least $k-3$ equal summands.

\subsection{Outline of the proof}
We first construct a coloring modulo $5$ with three variable endpoints.
Three inequalities for the two sum-free classes determine the largest
possible last endpoint. Equality requires the residue of $k-1$ to be
invertible modulo $5$. When it is zero, the endpoint decreases by one.

For the converse we ask which restrictions on the colors near
$0,u,\ldots,9u$ hold in every admissible coloring of $[N_k]$.
For $5\nmid u$ and $u\ge11$ we use $193$ affine forms. For $5\mid u$ and $u\ge15$ we use $444$. These numbers are
independent of $k$. The calculation leaves a choice of residue and
determines only part of the coloring.

To see why such local information suffices, write
$au+t=(a+1)u-(u-t)$ for $0<t<u$. An identity involving $au+t$
and points at smaller offsets may exclude a color at $au+t$.
The same identities apply as $t$ increases, since they are identities
in $u$ and $t$. When the resulting restrictions reach the neighborhood
of the next multiple of $u$, the two descriptions must agree.
This determines the residue in the ordinary case and forces $u$ to be
odd for the exceptional family modulo $4$. Once the classification
is known, three explicit sums rule out each extension to $[N_k+1]$.

Computer-assisted proofs in this area include Heule's determination
of the fifth Schur number~\cite{H} and the computations of Chang,
De Loera and Wesley~\cite{CDW}. For the diagonal equation
$x+(k-1)y=z$, Khamseh and Safareh~\cite{KS} use a fixed collection
of polynomial identities. Here the finite assertions concern all
colorings at the proposed extremal length. Section~\ref{methods}
explains how to verify them. The inductions in
Sections~\ref{rigidity} and~\ref{exceptional} then apply to arbitrary
$k$. We prove Theorems~\ref{value}--\ref{main} in Section~\ref{extension}
and Theorem~\ref{sharp} in Section~\ref{optimality}.

\section{A lower bound for \texorpdfstring{$\Sval$}{S(3;2,2,k)}}\label{lower}
For $j\in\{0,1,2,3,4\}$ and $5\nmid\alpha$ put
\[
 I_j=\{n\in\mathbb N:n\equiv j\alpha\pmod5\}.
\]
In particular, $I_i+I_j\subseteq I_{i+j}$, where subscripts are read
modulo $5$. Set $K=5k$ and $H=K-5$. Choose integers satisfying
\[
 0<\alpha<\beta<\gamma<K,\qquad
 5\nmid\alpha,\qquad \beta\equiv3\alpha,\quad
 \gamma\equiv4\alpha\pmod5.
\]
On $[K+\gamma-1]$ define $R,B,G$ by Table~\ref{base}. Each entry
in row $j$ is intersected with $I_j$ and with the interval under
consideration. A dash denotes the empty set.
\begin{table}[htbp]
\centering\caption{The coloring of $[K+\gamma-1]$ by residue class $I_j$.}\label{base}

\begin{tabular}{cccc}
\toprule
$j$& Red & Blue & Green\\\midrule
0 & --- & $n\ge K$ & $n<K$\\
1 & $n\ge K+\alpha$ & $n\le \alpha$ & $\alpha<n<K+\alpha$\\
2 & all & --- & ---\\
3 & $n\le \beta$ & $n\ge K+\beta$ & $\beta<n<K+\beta$\\
4 & --- & $n\le \gamma$ & $n>\gamma$\\\bottomrule
\end{tabular}
\end{table}

\begin{prop}\label{criterion}
The coloring in Table~\ref{base} is valid if and only if
\begin{align}
 \alpha+\gamma\le H,\qquad 2\gamma-\beta\le H,\qquad
 2\beta-\alpha\le H,\label{basic}\\
 \gamma\le\alpha+\beta,\qquad
 \beta\le3\alpha\ \text{ whenever }k\ge3.\label{green}
\end{align}
The first inequality of \eqref{green} is required also for $k=2$.
\end{prop}
\begin{proof}
\emph{The red class.}
Let $x,y\in R$. The possible indices are $1,2,3$. If both indices
are $1$, then $x+y\ge2(K+\alpha)>K+\gamma-1$. Indices $1,2$
give a sum in $I_3$ exceeding $\beta$. The pairs $(1,3),(2,2),(2,3)$
give sums in $I_4\cup I_0$. It remains to consider $x,y\in I_3$.
Here $x+y\le2\beta$ and the least red integer in $I_1$ is $K+\alpha$.
Since $2\beta\equiv\alpha\pmod5$, the required strict inequality
$2\beta<K+\alpha$ is equivalent to $2\beta-\alpha\le H$.
If it fails, $\beta$ and $K+\alpha-\beta$ are red and have red sum.

\emph{The blue class.}
The blue integers in $I_0\cup I_3$ are at least $K$, so no two
of them have sum in our interval. Adding one of them to a blue integer
in $I_1\cup I_4$ gives a sum greater than $\gamma$ in
$I_1\cup I_2\cup I_4$. Two indices $1$ give index $2$. The remaining
pairs have indices $(1,4)$ and $(4,4)$, with first possible blue
targets $K$ and $K+\beta$, respectively. Hence we require
\[
 \alpha+\gamma<K,\qquad 2\gamma<K+\beta.
\]
These are the first two inequalities of \eqref{basic}, by congruence
modulo $5$. If either fails, the corresponding pair
$(\alpha,K-\alpha)$ or $(\gamma,K+\beta-\gamma)$ gives a blue
Schur triple. In all three counterexamples the summands are positive
and the target is at most $K+\gamma-1$.

\emph{The green class.}
Suppose $x_1,\ldots,x_k\in G$ and $s=\sum_i x_i\le K+\gamma-1$.
Write $x_i=5+e_i$. Then
\[
 e_i\ge0,\qquad \sum_i e_i=s-K<\gamma.
\]
In $I_1,I_3,I_4$ the least possible excesses are $\alpha,\beta,\gamma$,
respectively. Thus no summand belongs to $I_4$. Assume \eqref{green}.
If some summand belongs to $I_3$, all other summands belong to $I_0$,
since $\gamma\le\alpha+\beta<2\beta$. Hence $s\in I_3$ and
$s\ge K+\beta$.

Otherwise let $q$ count the summands in $I_1$. For $k\ge3$ we have
$\gamma\le4\alpha$, whence $q\le3$. For $k=2$ this is immediate.
If $q=2$, then $s\in I_2$. For $q=0,1,3$ the sum lies in $I_q$
and is at least $K,K+\alpha,K+\beta$, respectively. In each case
$s\notin G$.

Conversely, if $\alpha+\beta<\gamma$, then
\[
 (5+\alpha)+(5+\beta)+5(k-2)=K+\alpha+\beta\in G\cap I_4.
\]
If $k\ge3$ and $3\alpha<\beta$, then
$3(5+\alpha)+5(k-3)=K+3\alpha\in G\cap I_3$.
Both sums have $k$ green summands, as required.
\end{proof}

\begin{prop}\label{opt}
Among valid colorings given by Table~\ref{base} the unique triple maximizing $\gamma$ is
\[
 (\alpha,\beta,\gamma)=(k-1+\eps,\ 3k-3-2\eps,\ 4k-4-\eps).
\]
\end{prop}
\begin{proof}
Adding the three inequalities in \eqref{basic} with weights $1,2,1$ gives $5\gamma\le4H$. Equality forces all three to be tight, whence $\alpha=k-1$, $\beta=3(k-1)$, $\gamma=4(k-1)$. This works precisely when $5\nmid k-1$.

Otherwise $\gamma\le4k-5$. At equality \eqref{basic} gives $\alpha\le k$, $\beta\ge3k-5$ and $2\beta\le6k-5$. Thus $\beta\le3k-3$ and $\alpha\ge \gamma-\beta\ge k-2$. Since $\alpha\equiv-\gamma\equiv1\pmod5$, we get $\alpha=k$, and $\beta\equiv3\alpha\pmod5$ forces $\beta=3k-5$. These parameters satisfy all conditions, including at the first exceptional value $k=6$.
\end{proof}
The interval obtained in Proposition~\ref{opt} has length $K+\gamma-1=N_k$.

\begin{cor}\label{free}
For the maximizing triple the colors at all points of
\[
 F=\{2\alpha+5,2\alpha+10,\ldots,K+\beta-\alpha-5\}
\]
can be chosen independently from all three colors.
\end{cor}
\begin{proof}
Since $F\subseteq R\cap I_2$, it suffices to show that $B\cup F$
is sum-free and that $G\cup F$ is $k$-sum-free. For the maximizing
triple we have $\beta\le3\alpha$ and $\gamma\le4\alpha$, also when $k=2$.

\emph{The set $B\cup F$.} If $x,y\in B$ and $x+y\in I_2$, their
indices are either $1,1$ or $3,4$. In the first case $x+y\le2\alpha$
and in the second $x+y>K+\beta$. Thus $x+y\notin F$.
Now take $x\in F$ and $y\in B$. Table~\ref{mixed} covers all four cases.
\begin{table}[htbp]
\centering\caption{Sums with $x\in F$ and $y\in B$.}\label{mixed}

\begin{tabular}{ccl}
\toprule
Index of $y$ & Index of $x+y$ & Bound on $x+y$\\\midrule
$0$ & $2$ & $x+y\ge K+2\alpha+5>\max F$\\
$1$ & $3$ & $x+y\le\max F+\alpha<K+\beta$\\
$3$ & $0$ & $x+y\ge K+\beta+2\alpha+5>K+\gamma-1$\\
$4$ & $1$ & $x+y>\alpha$\\\bottomrule
\end{tabular}
\end{table}
Finally $F+F\subseteq I_4$ and $2\min F=4\alpha+10>\gamma$.

\emph{The set $G\cup F$.} As in Proposition~\ref{criterion}, let
$E$ be the excess of a sum of $k$ elements over $K$. We need only
consider $E<\gamma$. An element of $F$ contributes at least $2\alpha$.
Thus there is at most one such summand. If it occurs, the inequalities
$\gamma\le\alpha+\beta$ and $\gamma\le4\alpha$ exclude a summand
from $I_3$ or $I_4$ and two summands from $I_1$. With one summand
from $I_1$ the sum belongs to $I_3$ and is at least
$K+3\alpha\ge K+\beta$. With all other summands in $I_0$ it
belongs to $I_2$ and is at least $K+2\alpha>\max F$.
If all summands belong to $G$, the proof of Proposition~\ref{criterion}
shows that a sum in $I_2$ requires two summands from $I_1$, and
again the sum exceeds $\max F$.
\end{proof}
The progression $F$ has $(K+\beta-3\alpha-5)/5=u-\eps$ elements.
Since $\alpha\notin F$ is blue, interchanging red and blue yields a
disjoint set of colorings. In particular,
\[
 \Sval\ge N_k+1,\qquad \mathcal E(k)\ge 2\cdot3^{u-\eps}.
\]
In Section~\ref{exceptional} we shall see that, when $5\mid u$,
two more positions admit a choice between red and green.

\section{Finite sets of affine forms}\label{methods}

We explain the finite part of the proof of the upper bound. Let
$V$ be a finite set of pairs of integers. For a fixed positive integer
$q$, associate with each $p=(a,b)\in V$ the form
$f_p(k)=(ak+b)/q$. In the two applications $q$ is $1$ or $5$.
We use this model in Lemma~\ref{seed} for $5\nmid u$ and $k\ge12$,
and in Lemma~\ref{excseed} for $5\mid u$ and $k\ge16$.
Smaller instances are treated on the integer intervals themselves.
Whenever all the indicated vertices belong to $V$, we exclude the
following monochromatic sets, called \emph{supports}, in the specified
colors.
\begin{align}
 &p,\ r,\ p+r &&\text{in red or blue},\label{red}\\
 &p,\ r,\ (0,d),\ p+jr+(d,-(1+j)d)
 &&\text{in green},\quad j\in\{1,3\}.\label{gre}
\end{align}
Indeed, for $p=(a,b)$ and $r=(s,t)$, the last form in \eqref{gre} is
\[
 f_p(k)+j f_r(k)+(k-1-j) f_{(0,d)}(k).
\]
Consequently, whenever
the forms take integer values in $[N_k]$, an admissible coloring
$\Delta$ of $[N_k]$ induces the coloring $p\mapsto\Delta(f_p(k))$ of
$V$ avoiding these supports. Two distinct forms can take the same value.
The induced coloring then assigns them the same color. We may omit this
equality from the finite problem, since doing so only enlarges the set
of colorings under consideration.

\subsection{The clauses}
For each vertex $i$ and color $c$ introduce a variable $X_{i,c}$.
Require at least one color at each vertex and, for every support $D$
forbidden in color $c$, include the clause
\[
                 \bigvee_{i\in D}\neg X_{i,c}.
\]
In the classification problems we also require at most one color at
each vertex. To show that every coloring satisfies one of a given list
of patterns, we add one clause for each pattern requiring a disagreement
with it. The precise clauses are given in Lemmas~\ref{seed}
and~\ref{excseed}. A counterexample to either lemma would therefore
satisfy all the clauses of the corresponding problem.

\begin{lemma}\label{fin}
Suppose a clause $C$ is accompanied by earlier clauses $D_1,\ldots,D_s$.
Let $L_0=C$, regarding clauses as sets of literals. If
\[
 D_i\setminus L_{i-1}=\{\ell_i\},\quad
 L_i=L_{i-1}\cup\{-\ell_i\}\quad(1\le i<s),
 \qquad D_s\subseteq L_{s-1},
\]
then $C$ follows from the earlier clauses. In particular, a sequence
of such steps ending in the empty clause proves unsatisfiability.
\end{lemma}
\begin{proof}
Suppose that an assignment satisfies the earlier clauses and falsifies
$C$. If it falsifies all literals of $L_{i-1}$, the only literal which
can satisfy $D_i$ is $\ell_i$. Hence it falsifies all of $L_i$.
Induction now shows that it falsifies $D_s$, a contradiction.
Applying this argument successively proves the last assertion.
\end{proof}

\subsection{Reproduction of the certificates}
\paragraph{Certificates used in the proof.}
The classification requires the eight derivations in Table~\ref{certord}
(Lemma~\ref{seed}) and the three in Table~\ref{certexc}
(Lemma~\ref{excseed}). These eleven certificates contain $14\,649$
clause additions. The remaining finite arguments use the induction
in Table~\ref{steps}, the $49$ trials in Table~\ref{trials},
the enumeration for $k=2$ in Section~\ref{extension} and the
small cases of Lemma~\ref{single} in Tables~\ref{short} and~\ref{sol}.

\paragraph{Additional checks.}
The six separate threshold certificates ($14\,619$ additions) and the
direct enumeration for $k=7$ serve only as consistency checks.
The upper bound follows from the classification and the explicit
sums excluding all three colors in Section~\ref{extension}.

\paragraph{Clause order and verification.}
Number the vertices from $0$ in lexicographic order, or in increasing
order on a numerical interval. Use $3i+c$ for $X_{i,c}$, where
$c=1,2,3$ corresponds to red, blue and green, respectively.
For \eqref{red} enumerate the ordered pairs in $V^2$. For \eqref{gre} enumerate every ordered pair, every constant vertex and both values of $j$, retaining targets in $V$. In particular the constant vertex has a distinguished role. On an integer interval use only $j\in\{1,3\}$ with $j\le k-1$.
Compute the target from the actual summands, omitting $z$ when $j=k-1$. Only after computing the target do we sort and remove repetitions in each support. Delete duplicate clauses. List the vertex clauses in vertex order, then the support clauses by color and, within each color, lexicographically by the increasing tuple of vertex indices. For classification, append the pairwise exclusions and finally the pattern clauses in the order specified in Lemmas~\ref{seed} and~\ref{excseed}.
The pairwise exclusions at a vertex are ordered by the pairs
$(1,2),(1,3),(2,3)$. A proof line lists the signed integers of $C$,
a zero, and the indices of $D_1,\ldots,D_s$, with clauses numbered
from $1$. The checker appends each verified clause to the list.
The supplement includes two implementations that reconstruct the input
clauses independently within the same research project. Verification
of the certificates requires only integer arithmetic and the rule of
Lemma~\ref{fin}.

\section{The case \texorpdfstring{$k\not\equiv1\pmod5$}{k not congruent to 1 modulo 5}}\label{rigidity}

Throughout this section $u=k-1\ge2$, $5\nmid u$ and $N=N_k=9u+4$.
Our aim is to prove that the construction of Section~\ref{lower}
accounts for all valid colorings, even under the weaker hypothesis
on green.

\begin{theorem}\label{classification}
On $[N]$ the admissible colorings are precisely the valid colorings.
Up to interchanging red and blue, they are obtained from Table~\ref{base}
with $(\alpha,\beta,\gamma)=(u,3u,4u)$ by assigning arbitrary colors to
\[
  F=\{2u+5i:1\le i\le u\}.
\]
In particular the number of labeled extremal colorings is $2\cdot3^u$.
\end{theorem}

Let $P_u$ denote the coloring in the theorem, with a star in each
position of $F$. We say that a coloring agrees with $P_u$ if it agrees
at every position other than a star. Table~\ref{ordinary}
gives $P_u$ on $I_j=\{n:n\equiv ju\pmod5\}$. In each row a cutoff
belongs to the interval on its left.
\begin{table}[htbp]
\centering\caption{The ordinary pattern $P_u$. A star allows any color.}\label{ordinary}

\begin{tabular}{cll}
\toprule
$j$ & Cutoffs & Colors in increasing order\\\midrule
$0$ & $5u$ & $G,B$\\
$1$ & $u,6u$ & $B,G,R$\\
$2$ & $2u,7u$ & $R,*,R$\\
$3$ & $3u,8u$ & $R,G,B$\\
$4$ & $4u$ & $B,G$\\\bottomrule
\end{tabular}
\end{table}
For example, the last member of $I_1$ below $5k+u$ is $6u$.
This explains the second cutoff in row $1$. In row $2$ the stars
are precisely the members of $I_2\cap(2u,7u]$.

\subsection{The colors near the multiples of \texorpdfstring{$u$}{u}}
For $d=5,10$ let
\[
 W_d=\{(a,b):0\le a\le9,\ |b|\le d,\ a=0\Rightarrow b>0,\
 a=9\Rightarrow b\le4\}\subset\Z^2.
\]
In this section $(a,b)$ represents $au+b$. For $u\ge11$ every form in $W_{10}$
lies in $[N]$. For $1\le r\le4$ define $P^{(r)}(a,b)$ on $W_5$ by
using the row $j\equiv a+br^{-1}\pmod5$ of $P_u$ and comparing
$(a,b)$ with $(i,0)$ lexicographically at each cutoff $iu$.
The comparison is lexicographic because $|b|\le5<u$ in this
application. For example $P^{(r)}(0,5)=G$ and $P^{(r)}(1,0)=B$
for every $r$. If $r\equiv u\pmod5$, the prescribed colors agree
with $P_u$ since $au+b\equiv(a+br^{-1})u\pmod5$.

\begin{lemma}\label{seed}
For $u\ge11$, after a possible red--blue exchange, every admissible
coloring induces one of the four patterns $P^{(r)}$ on $W_5$.
For $2\le u\le10$ with $5\nmid u$, it agrees with $P_u$
on the whole interval up to the same interchange.
\end{lemma}
\begin{proof}[Computer-assisted proof]
For the first assertion use the vertex set $W_{10}$ in lexicographic order.
Convert $au+b$ to $ak+(b-a)$ and generate \eqref{red} and \eqref{gre} in these
coordinates. In the original coordinates the green target from $(a,b),(s,t),(0,d)$
is $(a+js+d,b+jt-jd)$. For $u\in\{2,3,4,6,7,8,9\}$ use the interval itself and the
available equations as in Section~\ref{methods}.

After the support clauses, append the three
pairwise exclusions at each vertex, in order of vertex and then color pair.
For each candidate pattern $P$, append the single clause
\[
 \bigvee_{i:\,P(i)\in\{R,B,G\}}\neg X_{i,P(i)} .
\]
This requires a disagreement somewhere in the prescribed positions. For
$W_{10}$ use only positions in $W_5$ and take $r=1,2,3,4$ in turn, each time
including the original and the exchanged pattern. For an interval use $P_u$
and its exchange. Thus a satisfying assignment would witness a failure of
the claimed pattern condition. The certificates in Table~\ref{certord} derive the empty
clause by the verification rule of Lemma~\ref{fin}.
\begin{table}[htbp]
\centering\caption{Classification certificates for $5\nmid u$.}\label{certord}

\begin{tabular}{lrrr}
\toprule
$u$ or model & Vertices & Initial clauses & Derived clauses\\\midrule
2 &22&646&287\\
3 &31&1677&414\\
4 &40&2543&450\\
6 &58&6143&676\\
7 &67&9297&665\\
8 &76&11438&802\\
9 &85&13903&798\\
$W_{10}$ &193&40268&4081\\\bottomrule
\end{tabular}
\end{table}
Run \texttt{python3 rigid.py} to check the eight derivations. The program
evaluates $P^{(r)}$ at the representative $100+r$ because this preserves both
the residues and every comparison on $W_5$. These representatives are used
only to write the pattern clauses. The identities are formal.
\end{proof}

\subsection{Induction on the offset}
Fix the interchange of colors and the residue $r$ given by
Lemma~\ref{seed} for $u\ge11$. We do not yet know that $r\equiv u\pmod5$.
For $1\le t<u$, consider the nine integers
\[
             t,\ u+t,\ 2u+t,\ \ldots,\ 8u+t.
\]
We first determine some of their colors by induction on $t$.
In Table~\ref{words} $s\equiv tr^{-1}\pmod5$ and column $a$ refers
to $au+t$. A question mark means that the color will be determined
by a second induction. A star denotes a position which will be free.
\begin{table}[htbp]
\centering\caption{Partial color words for the forward induction.}\label{words}
$\displaystyle
\begin{array}{c|ccccccccc}
s\backslash a&0&1&2&3&4&5&6&7&8\\\hline
0&G&G&*&G&G&B&R&R&B\\
1&B&?&R&?&G&G&*&?&G\\
2&?&R&?&G&G&*&?&G&B\\
3&R&B&G&G&*&G&G&B&R\\
4&B&G&G&*&G&G&B&R&R
\end{array}
$
\end{table}

\begin{lemma}\label{forward}
Every letter $R,B,G$ of Table~\ref{words} holds at every offset $1\le t<u$.
Moreover $r\equiv u\pmod5$.
\end{lemma}
\begin{proof}
Here and below $h_j$ denotes the least positive representative of $jr$ modulo five. For $1\le t\le5$ the provisional row is $a+tr^{-1}$ modulo five.
Since $0<t<u$, the comparison with any cutoff $iu$ depends only on
whether $a<i$. Reading the five rows gives every prescribed letter of
Table~\ref{words} at these offsets. For $6\le t<u$, assume the assertion
at all smaller offsets.  Use the notation
\[
 A_a=au,\quad A_{aj}=au+h_j,\quad D_{aj}=au-h_j,\qquad
 X_a=au+t,\quad X_{aj}=au+t-h_j,\quad Y_1=u-t .
\]
All $A,D$ entries used below belong to $W_5$. The $X_{aj}$ use the previously
proved word for $s-j$ modulo five since $1\le t-h_j<t$. The auxiliary
point $Y_1$ is positive and its color is derived in Table~\ref{steps}.

Table~\ref{steps} gives a sequence of exclusions for each $s$. In a column of
color $C$, both displayed points already have color $C$. Together with the
point in the second column they satisfy, in some order,
\[
  x+y=z \quad(C=R,B),\qquad x+y+5(u-1)=z\quad(C=G).
\]
The latter is allowed by \eqref{pat} with $j=1$ since 5 is green. Each pair
therefore excludes its column color. The dash identifies the forced color.
Only the rows of the current $s$ are used, from top to bottom.

For example, when $s=3$, the row for $Y_1$ uses
$Y_1+X_{02}=D_{12}$ and $Y_1+X_2+5(u-1)=D_{85}$.
It forces red, so $Y_1+X_1=A_2$ excludes red at $X_1$.
For $s=4$, the green exclusion at $X_0$ uses
$X_0+A_{14}+5(u-1)=X_{61}$ since $h_4+h_1=5$.
All the equalities can be checked by addition. The script
\texttt{forward.py} also checks each row coefficient by coefficient in
$u,t,1$ for each $r$. This proves the induction without using any question
mark or star as an assumption.

Finally let $d\in\{1,2,3,4\}$ represent $u$ modulo five. At $t=u-d$ we have $1\le t<u$ and $5\mid t$, independently of $r$. Hence the
first letter of word 0 forces green. The same point is $(1,-d)$ in $W_5$.
Below $u$ only row 0 is green and no position is starred. Hence
$1-dr^{-1}\equiv0\pmod5$, which proves $r=d$.
\end{proof}
\begin{table}[p]
\centering
\caption{Forward induction. Each pair excludes its column color and may include the target of the sum. A dash marks the forced color. In $X_{aj}, A_{aj}$ and $D_{aj}$ the digits $a,j$ are separate indices.}\label{steps}
\renewcommand{\arraystretch}{1.13}
\begin{tabular}{ccccc}
\toprule
$s$&Point&Red&Blue&Green\\\midrule
$0$&$X_{0}$&$A_{02},X_{02}$&$A_{01},X_{01}$&$\text{---}$\\
&$X_{6}$&$\text{---}$&$A_{01},X_{61}$&$X_{0},A_{15}$\\
&$X_{4}$&$D_{25},X_{65}$&$D_{15},X_{55}$&$\text{---}$\\
&$X_{5}$&$D_{25},X_{75}$&$\text{---}$&$X_{0},A_{05}$\\
&$X_{3}$&$D_{35},X_{65}$&$X_{12},A_{22}$&$\text{---}$\\
&$X_{8}$&$A_{02},X_{82}$&$\text{---}$&$X_{0},A_{35}$\\
&$X_{1}$&$A_{03},X_{13}$&$X_{55},D_{45}$&$\text{---}$\\
&$X_{7}$&$\text{---}$&$D_{15},X_{85}$&$X_{1},A_{15}$\\
\midrule
$1$&$X_{8}$&$A_{02},X_{82}$&$A_{01},X_{81}$&$\text{---}$\\
&$X_{2}$&$\text{---}$&$A_{13},X_{13}$&$X_{8},A_{15}$\\
&$X_{5}$&$A_{3},X_{2}$&$A_{01},X_{51}$&$\text{---}$\\
&$X_{0}$&$X_{03},A_{03}$&$\text{---}$&$X_{8},A_{35}$\\
&$X_{4}$&$X_{2},A_{2}$&$A_{4},X_{0}$&$\text{---}$\\
\midrule
$2$&$X_{7}$&$A_{02},X_{72}$&$X_{74},A_{04}$&$\text{---}$\\
&$X_{1}$&$\text{---}$&$A_{04},X_{14}$&$X_{7},A_{15}$\\
&$X_{4}$&$A_{21},X_{21}$&$D_{12},X_{52}$&$\text{---}$\\
&$X_{3}$&$A_{11},X_{21}$&$A_{31},X_{01}$&$\text{---}$\\
&$X_{8}$&$X_{83},A_{03}$&$\text{---}$&$A_{05},X_{3}$\\
\midrule
$3$&$X_{6}$&$A_{03},X_{63}$&$A_{04},X_{64}$&$\text{---}$\\
&$X_{0}$&$\text{---}$&$X_{04},A_{04}$&$X_{6},A_{15}$\\
&$X_{3}$&$A_{12},X_{22}$&$D_{23},X_{53}$&$\text{---}$\\
&$X_{2}$&$A_{02},X_{22}$&$X_{02},A_{22}$&$\text{---}$\\
&$X_{7}$&$A_{03},X_{73}$&$\text{---}$&$X_{2},A_{05}$\\
&$X_{8}$&$\text{---}$&$A_{01},X_{81}$&$X_{2},A_{15}$\\
&$Y_{1}$&$\text{---}$&$D_{12},X_{02}$&$X_{2},D_{85}$\\
&$X_{1}$&$A_{2},Y_{1}$&$\text{---}$&$X_{6},A_{05}$\\
&$X_{5}$&$X_{63},D_{13}$&$X_{1},A_{4}$&$\text{---}$\\
\midrule
$4$&$X_{1}$&$X_{12},A_{02}$&$A_{01},X_{11}$&$\text{---}$\\
&$X_{5}$&$X_{64},D_{14}$&$A_{04},X_{54}$&$\text{---}$\\
&$X_{6}$&$X_{74},D_{14}$&$\text{---}$&$X_{1},A_{05}$\\
&$X_{7}$&$\text{---}$&$A_{01},X_{71}$&$X_{1},A_{15}$\\
&$X_{2}$&$A_{03},X_{23}$&$D_{34},X_{54}$&$\text{---}$\\
&$X_{4}$&$D_{24},X_{64}$&$A_{31},X_{11}$&$\text{---}$\\
&$X_{0}$&$X_{81},D_{81}$&$\text{---}$&$A_{14},X_{61}$\\
&$X_{8}$&$\text{---}$&$X_{84},A_{04}$&$X_{2},A_{15}$\\
\bottomrule
\end{tabular}
\end{table}

\subsection{Propagation from right to left}
It remains to determine the entries marked with a question mark.
The order of the next induction is important because two of the
colors needed for each step are obtained in the preceding step.
\begin{proof}[Proof of Theorem~\ref{classification}]
For $2\le u\le10$ with $5\nmid u$, necessity follows from
Lemma~\ref{seed} and sufficiency from Corollary~\ref{free}.
For $u\ge11$ use Lemma~\ref{forward}. Multiples of $u$ and the four points
above $9u$ are covered by $W_5$. All other points have a unique expression
$au+t$ with $0\le a\le8$ and $1\le t<u$. Since $r\equiv u$, the index of
such a point is $a+s$ modulo five. Comparing Table~\ref{words} with $P_u$
shows that the starred points are precisely the members of $F$ among these
points. The question marks are exactly
\[
  n,\quad n+2u,\quad n+6u,\qquad
  0<n<2u,\quad n\equiv2u\pmod5 .
\]
Indeed $n<u$ gives word 2 and $u<n<2u$ gives word 1.
Their required colors, in that order, are $R,B,G$.

For a positive integer $n\equiv2u\pmod5$ with $n<2u$, we prove
\[
  \Delta(n)=R,\qquad \Delta(n+2u)=B,\qquad \Delta(n+6u)=G
\]
in decreasing order of $n$. Thus $n$ runs through $2u-5,2u-10,\ldots$
as long as it is positive. We may assume that $n+5$ is red and
$n+2u+5$ is blue. For the first step these are $2u$ and $4u$,
respectively, whose colors follow from Lemma~\ref{seed}. The same
lemma gives the colors red and blue at $2u-5$ and $4u-5$.

\emph{First, $n+2u$ is blue.} It cannot be red since
$(2u-5)+(n+5)=n+2u$. It cannot be green since $n+7u$ is green
(row 4 above $4u$) and $(n+2u)+5u=n+7u$ uses $u$ copies of 5.

\emph{Next, $n+6u$ is green.} It cannot be blue since
$(4u-5)+(n+2u+5)=n+6u$. It cannot be red since $h_3$ and
$n+6u+h_3$ are red. The first is in row 3 below $3u$ and the second in
row 1 above $6u$ and at most $8u-1$.

\emph{Finally, $n$ is red.} Green would give the forbidden sum
$n+(u+5)+5(u-1)=n+6u$, as $u+5$ is green. For $n>u$ the blue terms
$u,n-u$ sum to $n$. For $n<u$ both $h_4$ and $n+h_4$ are blue, since
$u-n\equiv4u\pmod5$ gives $n+h_4\le u$. Thus blue is also impossible.
To check the order of dependence, the three deferred sets lie in
rows 2, 4 and 3, in $(0,2u)$, $(2u,4u)$ and $(6u,8u)$, respectively.
In particular $n+7u$ is beyond the deferred part of row 4, while
$n+6u+h_3$ belongs to row 1. Neither is starred. The blue witnesses
below or at $u$ belong to rows 1 and 4, outside the deferred sets.
Thus the only data passed from the preceding step are the colors
of $n+5$ and $n+2u+5$.

This proves necessity. Corollary~\ref{free} gives sufficiency even for the full
green equation. The orientations are disjoint at $u$ and the $u$ stars are
independent, giving $2\cdot3^u$ colorings.
\end{proof}

\begin{cor}\label{distribution}
Summing over the labeled colorings of Theorem~\ref{classification} gives
\[
 \sum X^{|R|}Y^{|B|}Z^{|G|}
 =2(XY)^{2u+2}Z^{4u}(X+Y+Z)^u.
\]
Exactly $2\cdot3^{\lceil u/2\rceil}$ extremal colorings are invariant under
$n\mapsto N+1-n$.
\end{cor}
\begin{proof}
The reflection $n\mapsto9u+5-n$ exchanges rows 0 and 4, exchanges rows 1
and 3, and reverses row 2. Inspection of the cutoffs shows that it preserves
the prescribed colors and reverses the order of $F$. Each of rows
$0,1,3,4$ contributes exactly $u$ prescribed green entries. The red
positions in row 2 occur in two reflected blocks of $\lceil2u/5\rceil$
points each. Rows 3 and 1 supply two reflected blocks of $\lceil3u/5\rceil$
red points each. Since $5\nmid u$, this totals $2u+2$. Subtraction gives
the same number of prescribed blue points. Each free choice contributes a
factor $X+Y+Z$, and symmetry leaves one choice per reflection orbit in $F$.
\end{proof}

\section{The case \texorpdfstring{$k\equiv1\pmod5$}{k congruent to 1 modulo 5}}\label{exceptional}

Write $u=k-1=5m$ with $m\ge1$, so that $N=N_k=9u+3$.
Here the construction of Section~\ref{lower} has $u-1$ free
positions. Two further positions admit either red or green.
Together these choices give the first term of the formula below.
To obtain the second term we shall have to count pairs of subsets
subject to an additive restriction.

\begin{theorem}\label{exceptioncount}
Put $d=\lfloor(u+3)/8\rfloor$. Then
\begin{equation}\label{exceptionformula}
\mathcal E(5m+1)=8\cdot3^{u-1}
+\mathbf 1_{\{m\ {\rm odd}\}}
\left((u+3-2d)2^u+2^d(2^{d+1}-1)\right).
\end{equation}
Every admissible coloring of $[N]$ is valid. Up to exchanging red
and blue the complete list consists of the two types below, with the
restrictions in Proposition~\ref{four}.
\end{theorem}

We give the two descriptions in the orientation $\Delta(1)=B$.
Lemma~\ref{excseed} will imply that $\Delta(1)\ne G$. A string of colors in a cell denotes the set of
available colors. In particular $*$ means all three.

\subsection{Colorings of type 5}
Table~\ref{fiveD} gives $D_5(n)$, the set of colors allowed at $n$. We read row
$j$ if $n\equiv j\pmod5$, including each cutoff in the interval
on its left. For example, the only member of row $1$ in
$(6u,6u+1]$ is $6u+1$, and $D_5(6u+1)=\{R,G\}$.
\begin{table}[htbp]
\centering\caption{Type 5 domains $D_5(n)$ for $n\equiv j\pmod5$.}\label{fiveD}

\begin{tabular}{cll}
\toprule
$j$ & Successive cutoffs & Successive domains\\\midrule
0 & $5u$ & $G,B$\\
1 & $u+1,\ 6u,\ 6u+1$ & $B,G,RG,R$\\
2 & $2u+2,\ 7u+1,\ 7u+2$ & $R,*,RG,R$\\
3 & $3u-2,\ 8u+2$ & $R,G,B$\\
4 & $4u-1$ & $B,G$\\\bottomrule
\end{tabular}
\end{table}
\begin{prop}\label{five}
Every choice $\Delta(n)\in D_5(n)$ gives a valid coloring.
There are $4\cdot3^{u-1}$ such colorings with $\Delta(1)=B$.
\end{prop}
\begin{proof}
With the notation of Section~\ref{lower}, we have
$(\alpha,\beta,\gamma)=(u+1,3u-2,4u-1)$.
Corollary~\ref{free} supplies the $u-1$ stars
$2u+7,2u+12,\ldots,7u-3$. The two additional choices are at
$6u+1$ and $7u+2$. Neither can affect blue. Even with both available in
red, the largest sum of two red terms of index 3 is $6u-4$ and the
smallest red entry of index 1 is $6u+1$. Two red terms of index 1
exceed $N$, and indices 1 and 2 give a sum above the red part of row 3.
All other pairs miss the red rows.

Neither new point can occur as a green summand, since even $6u+1+5u>N$.
For a green sum in $[N]$, the excess over $5k$ is at most $4u-2$.
The least excesses of individual summands from rows $1,2,3$ are
$u+1,2u+2,3u-2$, respectively. A summand from row $4$ alone
would contribute at least $4u-1$. If row $3$ occurs, the other
summands must all be in row $0$, since $(3u-2)+(u+1)>4u-2$.
Otherwise, writing $q_i$ for the number of summands in row $i$,
we obtain
\[
 (q_1+2q_2)(u+1)\le4u-2,\qquad q_1+2q_2\le3.
\]
Thus a sum in row $1$ is at least $6u+6$, and a sum in row $2$ is
at least $7u+7$. Neither $6u+1$ nor $7u+2$ can be such a sum.
This proves that all $4\cdot3^{u-1}$ choices are valid.
\end{proof}

\subsection{Colorings of type 4}
Here $u$ must be odd. Use row $j$ when $n\equiv ju\pmod4$ and let
$D_4(n)$ be given by Table~\ref{fourD}, with the same cutoff convention.
\begin{table}[htbp]
\centering\caption{Type 4 domains $D_4(n)$ for $n\equiv ju\pmod4$.}\label{fourD}

\begin{tabular}{cll}
\toprule
$j$ & Successive cutoffs & Successive domains\\\midrule
0 & $4u,\ 8u+4$ & $G,RB,B$\\
1 & $u,\ 5u$ & $B,RB,G$\\
2 & $2u,\ 6u$ & $R,G,B$\\
3 & $3u,\ 7u-1,\ 7u$ & $B,G,RG,R$\\\bottomrule
\end{tabular}
\end{table}
The choices of red and blue in rows $1$ and $0$ are subject to
conditions on their indices. To state these conditions, write
\[
 X_i=u+4i\ (0\le i\le u),\qquad Y_j=4u+4j\ (1\le j\le u+1).
\]
Let $I$ and $J$ be the indices of blue points in these progressions.
In particular $0\in I$. Put $M=\max I$ and $H=\lfloor(7u+3)/4\rfloor$.

\begin{prop}\label{four}
A coloring within the type 4 domains is valid exactly when
\begin{align}
 & (I+I)\cap [u+1,H]=\varnothing,\label{sumI}\\
 & J\subseteq\{j: \max(d,M)<j\le u+1\},\label{sumJ}\\
 & \text{if $7u$ is red, then $M=u$ and $u+1\in J$.}\label{seven}
\end{align}
Here $I+I$ includes doubles. These conditions are also necessary for
admissibility.
\end{prop}
\begin{proof}
\emph{The green class.}
The least green integer is $4$. If $k$ green integers have sum at
most $N$, their total excess over $4k$ is at most $5u-1$.
A summand from row $2$, $3$ or $1$ contributes at least $2u$, $3u$
or $5u$, respectively. Apart from row $0$ we can therefore have
one or two summands from row $2$, or just one from row $3$.
A sum in row $0$ exceeds $4u$, a sum in row $2$ exceeds $6u$ and
a sum in row $3$ exceeds $7u$. None is green.

\emph{The red class.}
Suppose $x,y,x+y$ are red. A summand of index $0$ is at least
$4u+4$. Paired with an index $0,1,2$ or $3$, it gives a sum
greater than $8u+4,5u,2u$ or $N$, respectively, in the corresponding
row. Two indices $1$ give a sum greater than $2u$ in row $2$.
Two indices $2$ give a sum at most $4u$ in row $0$. The pair
$(2,3)$ gives a sum greater than $5u$ in row $1$, and $(3,3)$
gives a sum greater than $N$. For the pair $(1,2)$ we have
$x+y\le5u+2u=7u$, while for $(1,3)$ we have
$x+y\ge(u+4)+7u=8u+4$.

In the first case the least possible red target is $7u$ and in the
second the greatest is $8u+4$. Hence equality is necessary in each.

\emph{The blue class.}
The sum of two row 1 points is forbidden if it lies in
$(6u,N]$. If either point is at most $u$, the sum is at most $6u$.
Otherwise this test is precisely \eqref{sumI}. Two blue row 0 entries
must sum above $N$ (any in-range sum is at least $8u+8$ and hence blue), equivalently the smallest such entry must exceed
$N/2$. This gives $j>d$ for $j\in J$. A blue row 0 entry larger than
$8u+4$ already satisfies this test.

A point $Y_j$ with $j\le M$ cannot be blue. If $Y_j>X_M$ then
$Y_j-X_M$ is in row 3 and at most $3u$, hence blue. If $Y_j<X_M$
then $X_M-Y_j$ is in row 1 below $u$, also blue. Equality is impossible.
Conversely $Y_j>4u+4M=X_M+3u$ for $j>M$. This excludes all blue
relations of the forms $1+3\to0$ and $0+1\to1$ in row indices.
The other blue pairs are harmless. Indices 0 and 2 exceed $N$, 0 and 3
exceed the blue range of row 3, 1 and 2 exceed that same range, 2 and 2
exceed $N$, 2 and 3 exceed the blue range of row 1, and 3 and 3 give
at most $6u$ in row 2. This proves \eqref{sumJ}.

If $7u$ is red, the first red relation requires $X_u$ blue, or $M=u$.
Then $1\notin I$ by \eqref{sumI} since $u+1\le H$. Thus $X_1$ is red
and the second relation requires $Y_{u+1}$ blue. Conversely those two
blue choices suffice. All exclusions used for necessity were Schur triples.
\end{proof}

\subsection{Enumeration of the colorings of type 4}
To count the possible sets $I$, first observe that $2i$ cannot belong
to $[u+1,H]$ for any $i\in I$. Put
\[
 L=\frac{u-1}{2},\qquad h=\lfloor H/2\rfloor+1=u-d+1.
\]
The last equality follows from
$\lfloor(7u+3)/8\rfloor=u-\lceil(u-3)/8\rceil=u-d$ for odd $u$.
Consequently $I\subseteq[0,L]\cup[h,u]$.

\emph{Case 1. $M\le L$.}
Condition~\eqref{sumI} is automatic, and $7u$ must be green.
If $M=0$, then $I=\{0\}$. If $M>0$, any subset of $[1,M-1]$
may be added to $\{0,M\}$, with the interval interpreted as empty
for $M=1$. By \eqref{sumJ} the number of colorings in this case is
\[
 \sum_{M=0}^{L}2^{\max(M-1,0)}2^{u+1-\max(d,M)}
 = (L-d+2)2^u .
\]
Indeed the terms through $d$ sum to $2^{u+1}$ and each later term is $2^u$.

\emph{Case 2. $M\ge h$.}
Let $i\in I\cap[0,L]$. Since $i+M\le L+M\le H$,
condition~\eqref{sumI} implies $i\le u-M$. Conversely, arbitrary low indices up to $u-M$ and high
indices from $h$ to $M$ are compatible. Two high indices sum above $H$.
With 0 and $M$ fixed there are $2^{u-M}2^{M-h}=2^{d-1}$ choices for $I$.
For green at $7u$ there are $2^{u+1-M}$ choices for $J$.
For red there is one additional choice when $M=u$. This contributes
\[
 2^{d-1}\left(\sum_{M=h}^u 2^{u+1-M}+1\right)
 =2^{d-1}(2^{d+1}-1).
\]
Doubling the two counts for the exchange gives the second term of
\eqref{exceptionformula}. The two types are disjoint since $4$ is green
exactly in type 4. It remains to prove that no other colorings occur.

\subsection{Forcing the exceptional patterns}
There is one point to settle before the two families can be compared
with an arbitrary coloring. For type $4$ the row of $au+b$ depends
on $u\bmod4$, and we have yet to show that $u$ is odd.
For $p=4$ we therefore allow either $r=1$ or $r=3$ provisionally.
For $p=5$ set $r=1$ for indexing offsets, keeping $u\equiv0\pmod5$.
For a point $au+b$ near a multiple of $u$, the row is $a+br^{-1}$
modulo 4 in the first case and $b$ modulo 5 in the second.
Use the cutoffs of $D_p$ by lexicographic comparison of coefficients
and constant terms. For $|b|\le9$ and $u\ge15$ these comparisons agree
with numerical comparisons whenever the row multiplier is correct.

\begin{lemma}\label{excseed}
If $u\ge15$, every admissible coloring, after a possible red--blue
exchange, satisfies one of the three provisional patterns derived from Tables~\ref{fourD} and~\ref{fiveD} on
\[
 Z_9=\{au+b:0\le a\le9,\ |b|\le9,\ 1\le au+b\le9u+3\}.
\]
The constraints are imposed on every displayed representation of a point.
For $u=5,10$ the same conclusion holds on the whole interval with the
actual row multipliers, using type 4 only for $u=5$.
\end{lemma}
\begin{proof}[Computer-assisted proof]
Use the following 444 pairs $(a,b)$ representing $am+b$, where $m=u/5$:
\[
 0\le a\le45,\quad |b|\le
 \begin{cases}14&5\mid a,\\2&5\nmid a,\end{cases}
 \quad a=0\Rightarrow b>0,\quad a=45\Rightarrow b\le3.
\]
For $m=3$ the values lie in $[138]$. Since every slope in $m$
lies in $[0,45]$, the forms take values in $[45m+3]$ for all $m\ge3$. Generate the Schur supports by addition. The green target from
$(a,b),(s,t),(0,v)$ with weight $j=1,3$ on the second point is
\[
 (a+js+5v,\ b+jt-jv).
\]
This is \eqref{pat} because the number of copies of $v$ is $5m-j$.
Use the same vertex and clause order and pairwise exclusions as in
Lemma~\ref{seed}. For each prospective domain pattern $D$ append the clause
\[
 \bigvee_i\ \bigvee_{c\notin D(i)} X_{i,c}
\]
over its tested positions. This clause demands at least one violation.
Test $(p,r)=(4,1),(4,3),(5,1)$, each in both orientations, on the pairs
with $5\mid a$ and $|b|\le9$. For $u=5,10$ generate the concrete interval
clauses directly. Test type 5 first and then, for $u=5$ only, type 4,
each in both orientations.
\begin{table}[htbp]
\centering\caption{Classification certificates for $5\mid u$.}\label{certexc}

\begin{tabular}{lrrr}
\toprule
Instance & Vertices & Initial clauses & Derived clauses\\\midrule
$u=5$ &48&5512&536\\
$u=10$ &93&16036&837\\
Affine model &444&131011&5103\\\bottomrule
\end{tabular}
\end{table}
The three empty-clause derivations in Table~\ref{certexc} are checked by \texttt{exceptional.py}
using both the rule of Lemma~\ref{fin} and reverse traversal of the hints
by resolution. The latter resolves the last conflicting clause against the
preceding reasons in reverse order whenever the complementary pivot is present,
then checks that the result is a subset of the proposed clause.
\end{proof}

\subsection{Simultaneous induction to the left and right}
Assume $u\ge15$ and fix the orientation, $p$ and $r$ from
Lemma~\ref{excseed}. Define the words $P_s,Q_s$ as in Table~\ref{domains}.
Letters are domains, with $x=RB$, $y=BG$, $z=RG$ and $*=RBG$.
\begin{table}[htbp]
\centering\caption{Domain words for positive and negative offsets, respectively.}\label{domains}

\begin{tabular}{cccc}
\toprule
$p$&$s$&$P_s$&$Q_s$\\\midrule
4&0&\texttt{GxGGxGBRB}&\texttt{BRBGxGGxG}\\
4&1&\texttt{BRBGxGGxG}&\texttt{GxGGxGBRx}\\
4&2&\texttt{RBGxGGxGB}&\texttt{BGxGGxGBR}\\
4&3&\texttt{BGxGGxGBR}&\texttt{RBGxGGxGB}\\\midrule
5&0&\texttt{GGGGGxxxB}&\texttt{GGGGGxBBB}\\
5&1&\texttt{BGGGGzRRR}&\texttt{BBBByGGGG}\\
5&2&\texttt{RR*****zz}&\texttt{RRRzGGGGB}\\
5&3&\texttt{RRRGGGGyB}&\texttt{zz*****zR}\\
5&4&\texttt{BBBBGGGGG}&\texttt{ByGGGGzRR}\\\bottomrule
\end{tabular}
\end{table}

Here $P_s$ is read to the right of each multiple and $Q_s$ to the
left. Consider type $5$ with $5\mid t$. The point $5u+t$
has the second representation $6u-(u-t)$. Since $5\mid u$, the
relevant letters are the sixth letters of $P_0$ and $Q_0$. Both are
$x$, so even their intersection allows red and blue. To rule out red
we shall use
\[
             (2u+2)+(5u+t)=7u+t+2.
\]
This explains why the color at $7u+t+2$ must be settled first.

\begin{lemma}\label{excind}
For $5\le t\le u-5$ put $s\equiv tr^{-1}\pmod p$.
The colors at $au+t$ for $a=0,\ldots,8$ belong to $P_s$ in order.
Those at $au-t$ for $a=1,\ldots,9$ belong to $Q_s$ in order.
\end{lemma}
\begin{proof}[Computer-assisted proof]
For $5\le t\le9$ both signs are covered by the initial pattern. Comparing
the domains separately for each representation gives the stated
inclusions, even when the two sides overlap. At the smallest
parameter $u=15$ the only further step is $t=10$.
We give the finite induction step in detail to specify a verification
independent of the size of $u$. Assume the claim for smaller offsets
and take $10\le t\le u-5$. Use the following formal points:
\begin{enumerate}
\item the forms in $Z_5$ (defined as $Z_9$ with $|b|\le5$), with their
provisional domains,
\item $au+c(t-j)$ for $c=\pm1$ and $0\le j\le5$, taking
$a=0,\ldots,8$ for $+1$ and $a=1,\ldots,9$ for $-1$.
\end{enumerate}
For $1\le j\le5$ we have $5\le t-j<t$, so the domains are prescribed by $P$ or $Q$ at index
$s-jr^{-1}$ modulo $p$ by induction. Start the eighteen points with
$j=0$ at the full domain. Every form lies in the interval.
Treat each point as the triple of coefficients of $u,t,1$ without
identifying points that happen to evaluate equally.

For each pair of triples $A,B$, forbid red and blue on the whole
support $\{A,B,A+B\}$. Forbid green on
$\{A,B,A+B+(p,0,-p)\}$. Retain only supports contained in the list,
removing repeated vertices. The green rule uses $u-1$ copies of the
green number $p$, which belongs to the initial pattern. It therefore uses only
\eqref{pat} with weight 1.

Apply the following finite procedure. If every vertex of a forbidden
support except one is fixed to its forbidden color, delete that color
from the remaining vertex. More explicitly, for a support $S$
forbidden in color $c$ and $v\in S$, the rule is
\[
  D(w)=\{c\}\ \text{for all }w\in S\setminus\{v\}
  \quad\Longrightarrow\quad D(v)\gets D(v)\setminus\{c\}.
\]
Apply this rule until no domain changes or a domain becomes empty.
Every deletion preserves all colorings satisfying the constraints,
and each decreases the sum of the domain sizes.

Write $D_0$ for the resulting domains. For each of the eighteen
vertices $v$ with $j=0$, let $L(v)$ be the corresponding letter of
$P_s$ or $Q_s$, interpreted as a set of colors. For every
$c\in D_0(v)\setminus L(v)$, start with a fresh copy of $D_0$,
replace $D_0(v)$ in that copy by $\{c\}$ and apply the same rule.
Table~\ref{trials} gives the number of such trials in increasing order of $s$,
starting at $s=0$. Each instance has $210$ vertices. Supports are
counted separately for each forbidden color.
\begin{table}[htbp]
\centering\caption{Forbidden supports and trials in the exceptional induction.}\label{trials}

\begin{tabular}{ccrcr}
\toprule
$p$&$r$&Supports per instance&Trials by residue&Total trials\\\midrule
4&1&14\,573&$(6,8,5,6)$&25\\
4&3&14\,573&$(5,7,5,4)$&21\\
5&1&13\,827&$(0,1,1,1,0)$&3\\\bottomrule
\end{tabular}
\end{table}
In all $49$ trials a domain becomes empty. The program
\texttt{Checks/trials.py} verifies these counts and contradictions
using the displayed words. Thus every color outside $L(v)$ is
excluded, which proves the induction step.
\end{proof}

\begin{proof}[Proof of Theorem~\ref{exceptioncount}]
For $u=5,10$ the result follows from Lemma~\ref{excseed} and the preceding
analysis of the types. For $u\ge15$ first suppose that $p=4$. Choose
$b\in\{5,6,7,8\}$ congruent to $u$ modulo four. At $t=u-b$ we have $5\le t\le u-5$ and $4\mid t$ for either provisional phase. The first
letter of $P_0$ forces green. In the initial pattern the point $u-b$ lies below
$u$ and only row 0 there permits green. Thus $1-br^{-1}\equiv0\pmod4$,
so $u\equiv r\pmod4$. In particular $u$ is odd.

Every interior point $au+t$ with $5\le t\le u-5$ can now be read both
in $P_s$ and in $Q_{(u-t)r^{-1}}$ at the same position, since
$au+t=(a+1)u-(u-t)$. Both offsets lie in $[5,u-5]$. As all cutoff shifts have absolute value at most four, the block and the row determine the domain. The index of the second word is $1-s$ for type 4
and $-s$ for type 5. In type 4 the intersections are exactly the stated
domains. In type 5 a comparison of the five pairs of words leaves just
two discrepancies. At $5u+t$ with $t\equiv0\pmod5$ the intersection
is $RB$ instead of $B$. At $7u+t$ with $t\equiv2\pmod5$ it is
$RG$ instead of $R$.

All points outside the interior blocks are covered by the initial pattern.
For the second discrepancy $t\ge7$, and the identity
\[
 (u+6)+(u+t-1)+5(u-1)=7u+t
\]
excludes green as both displayed summands belong to the green part of
row 1. For the first discrepancy, $2u+2$ and $7u+t+2$ are now red. Indeed, if $t+2>u-5$, the latter point is within four units of $8u$ and the initial pattern applies. Otherwise the preceding discrepancy has been resolved.
Thus $5u+t$ cannot be red. In both arguments the required points are
within $[N]$. This proves membership in the corresponding domains in Tables~\ref{fourD} and~\ref{fiveD}. The
Schur restrictions of Proposition~\ref{four} are necessary, and the
sufficiency proofs cover all green sums. The counts already obtained
therefore prove \eqref{exceptionformula}.
\end{proof}

Table~\ref{counts} gives the first five values of \eqref{exceptionformula} by type.
\begin{table}[htbp]
\centering\caption{Labeled extremal colorings for the first five exceptional values of $k$.}\label{counts}

\begin{tabular}{rrrr}
\toprule
$k$ & Type 5 & Type 4 & $\mathcal E(k)$\\\midrule
6 &648&198&846\\
11 &157464&0&157464\\
16 &38263752&458780&38722532\\
21 &9298091736&0&9298091736\\
26 &2259436291848&738197624&2260174489472\\\bottomrule
\end{tabular}
\end{table}
The first row of Table~\ref{counts} recovers the count of Ahmed and Schaal \cite[Theorem 2.4]{AS}.
Their four groups before exchanging colors have sizes $324,64,32,3$.
Our two families have sizes $324$ and $99$ before the interchange.
They are distinguished by the least green integer, a property
unchanged by interchanging red and blue.

\section{Completion of the proof and consequences}\label{extension}

\begin{proof}[Proof of Theorems~\ref{value}, \ref{count} and~\ref{main}]
Suppose first that $k=2$. All three colors play the same role.
After naming them in order of first appearance, the valid colorings
of $[13]$ are precisely
\[
 \texttt{RBBRGG} \, c \,\texttt{GGRBBR},\qquad c\in\{R,B,G\}.
\]
For completeness, this short enumeration can be performed recursively.
Start with the empty word. At position $n$ try each color already
used and, if possible, the first unused color. Reject a choice $c$
if $\Delta(i)=\Delta(n-i)=c$ for some $1\le i\le n/2$. These are
exactly the new triples, since every summand is positive. The recursion
is included in \texttt{diagonal.py}. Each word uses all three colors,
so the number of labeled colorings is $3\cdot3!=18$. The pairs
$(1,13),(2,12),(5,9)$ exclude all three colors at $14$.
For this value of $k$ the only equation in \eqref{pat} is $x+y=t$.

Let $k\ge3$ and put $N=N_k$. By Theorems~\ref{classification}
and~\ref{exceptioncount} the admissible colorings of $[N]$
are precisely the valid ones and their number is as stated in
Theorem~\ref{count}. It remains to show that none extends to
$[N+1]$ even under the restricted condition.

Fix the orientation used in Tables~\ref{ordinary}, \ref{fiveD} and~\ref{fourD}. Each sum in Table~\ref{extend} is
equal to $N+1$, and its summands all have the color indicated by the column heading. In the last column $c(u-1)$ denotes $u-1$ copies of $c$.
\begin{table}[htbp]
\centering\caption{Monochromatic sums excluding each color at $N+1$.}\label{extend}
\small
\begin{tabular}{llll}
\toprule
Family & Red & Blue & Green\\\midrule
Ordinary & $2u+(7u+5)$ & $4u+(5u+5)$ & $(u+5)+(3u+5)+5(u-1)$\\
Type 5 & $(2u-3)+(7u+7)$ & $(4u-1)+(5u+5)$ & $(u+6)+(3u+3)+5(u-1)$\\
Type 4 & $2u+(7u+4)$ & $3u+(6u+4)$ & $(5u+4)+4+4(u-1)$\\\bottomrule
\end{tabular}
\end{table}
All the summands are prescribed by the corresponding pattern. For example, in
type $4$ the point $5u+4$ is in row $1$ above $5u$ and $4$ is
in the green part of row $0$. In the ordinary case $7u+5\le9u+4$
even for $u=2$, and in type $5$ we have $7u+7\le9u+3$ for $u\ge5$.
The green sums use \eqref{pat} with $j=1$. Interchanging red and
blue merely interchanges the red and blue columns. Consequently
\[
                 N<\Sval\le T(k)\le N+1,
\]
which proves all three assertions.
\end{proof}

\subsection{Colorings invariant under reflection}
Let $\rho(n)=N_k+1-n$. Although $\rho$ need not preserve Schur
triples, one may ask how many extremal colorings satisfy
$\Delta(\rho(n))=\Delta(n)$ for every $n$. Corollary~\ref{distribution}
answers this for $5\nmid u$ and $u\ge2$. The three words in the proof
above show that all $18$ colorings for $k=2$ have this property.

\begin{cor}\label{pal}
For $u=5m$ with $m\ge1$, the number of labeled extremal colorings
invariant under reflection is
\[
     2\cdot 3^{\lceil(u-1)/2\rceil}
       +\mathbf{1}_{\{m\ {\rm odd}\}}\,2^{(u+1)/2}.
\]
\end{cor}
\begin{proof}
Here $\rho(n)=9u+4-n$. For type $5$, reflection sends row $j$ to
row $4-j$ modulo $5$. In particular
\[
     \rho(6u+1)=3u+3,\qquad \rho(7u+2)=2u+2.
\]
Thus $6u+1$ must be green and $7u+2$ red. With these choices the
prescribed colors agree under reflection. Indeed, the green intervals
in rows $0$ and $4$ correspond, as do those in rows $1$ and $3$,
and the blue initial segments in rows $4$ and $1$ correspond to
the blue final segments in rows $0$ and $3$. In row $2$ the progression
from $2u+7$ to $7u-3$ is reversed. Its $u-1$ positions therefore
give $\lceil(u-1)/2\rceil$ independent choices of a color.

For type $4$, reflection sends row $j$ to row $1-j$ modulo $4$.
Since $\rho(7u)=2u+4$, the color at $7u$ must be green.
The green part of row $2$ now corresponds to the green part of row
$3$, and the green part of row $0$ to that of row $1$.
The red initial segment of row $2$ corresponds to the red final
segment of row $3$. The blue segments outside the two progressions
likewise correspond. On the progressions themselves,
\[
           \rho(X_i)=Y_{u+1-i}\qquad(0\le i\le u).
\]
Thus reflection invariance is equivalent, with $7u$ green, to
$J=\{u+1-i:i\in I\}$. By \eqref{sumJ},
$u+1-M=\min J>M$, so $M\le(u-1)/2$. Conversely, any subset
$I\subseteq[0,(u-1)/2]$ containing $0$ is possible. Indeed,
$I+I\subseteq[0,u-1]$ and $\min J\ge(u+3)/2>\max(d,M)$.
There are $2^{(u-1)/2}$ choices. Doubling each count for the two
orientations gives the formula.
\end{proof}

In particular, exactly $26$ of the $846$ colorings for $k=6$ are
invariant under reflection, $18$ of type $5$ and $8$ of type $4$.

\subsection{Single-point changes}
Join two labeled extremal colorings by an edge if they differ at
exactly one position. For graphs $G$ and $F$, write $G\mathbin{\times_{\mathrm C}}F$
for their Cartesian product. Its vertex set is $V(G)\times V(F)$.
Two vertices $(g,f)$ and $(g',f')$ are adjacent if and only if
either $g=g'$ and $ff'\in E(F)$, or $f=f'$ and $gg'\in E(G)$.
For $a\ge1$ and $q\ge2$, the Hamming graph $H(a,q)$ is the Cartesian
product of $a$ copies of $K_q$. Its vertices are the words in $[q]^a$,
and adjacency means differing in exactly one coordinate.
A median graph is a connected graph
in which every three vertices have a unique vertex lying on a shortest
path between each pair.

\begin{cor}\label{moves}
In each connected component, distance equals the number of differing
positions. For $k=2$ there are six copies of $H(1,3)=K_3$. For $k\ge3$ and
$5\nmid u$ there are two copies of $H(u,3)$. For $u=5m$
there are two copies of $H(u-1,3)\mathbin{\times_{\mathrm C}}H(2,2)$
and, precisely when $m$ is odd, two further components, both median graphs.
\end{cor}
\begin{proof}
For $k=2$ only the middle position varies within a fixed permutation,
and every color occurs at least twice outside it. In the ordinary case
the two orientations differ at $u$ and $2u$. In the exceptional case the
two orientations differ at 1 and 2, and the two types differ at 4 and 5. The green point in this pair is 4 for type 4 and 5 for type 5.
Hence no edge crosses these divisions. The independent choices give
the asserted products. Each edge changes one coordinate, and changing
each differing coordinate once attains the resulting lower bound on distance.

Fix an orientation of type 4. Encode a coloring by the bits for
membership in $I\setminus\{0\}$ and $J$, and a bit $e$ for red at $7u$,
using the reference orientation. By Proposition~\ref{four}, allowed
pairs $(I,J)$ with $e=0$ are closed under deleting any optional indices.
For $e=1$ the same holds provided $u\in I$ and $u+1\in J$ are retained.
If the two bits $e$ differ, label the endpoints so that the initial one
has $e=1$ and first change this bit to zero. In all cases, delete
indices absent from the destination and then insert
the missing destination indices. If both bits are 1 the two required
indices are common and stay in place. Each operation is legal, and
each differing position is changed once.

Finally, all restrictions are unary or binary. In particular
\eqref{sumJ} forbids $j\le d$ in $J$ and forbids simultaneous membership
of $i\in I$ and $j\in J$ for $j\le i$. Condition~\eqref{seven} gives two implications from $e=1$. The coordinatewise majority of three feasible
bit strings is feasible, since on any two coordinates at least one
input agrees with both majorities. Indeed, each majority is attained by
at least two inputs, and two subsets of size two in a three-element set
must intersect. By the distance formula, a vertex lies on a shortest
path between two inputs precisely when it agrees with them on every
coordinate on which they agree. Applying this criterion to the three
pairs forces exactly the majority string. The other components
contain a triangle, obtained by changing the color at a single ternary
position. Its three vertices have no median.
\end{proof}

\section{Necessary multiplicities in the green equation}\label{optimality}

Sufficiency and preservation in Theorem~\ref{sharp} concern
intervals of different lengths. To prove each necessary condition we assume that
$\mathcal F$ violates it. We construct a coloring of $[\Sval]$ which passes
all tests in $\mathcal F$ but already violates the full green condition
on $[\Sval-1]$. Its restriction witnesses failure of preservation
of the extremal set.

\subsection{Two summands of multiplicity one}
In this section a green solution means a sum of $k$ green integers
whose total is green. We count multiplicities only among the summands.

\begin{lemma}\label{single}
For every $k\ge2$ there is a coloring of $[\Sval]$ with sum-free red and
blue classes such that every green solution has at least two distinct summand
values of multiplicity one, and some green solution has total at most
$\Sval-1$.
\end{lemma}
\begin{proof}
Suppose first that $k\ge10$. We color the possibly longer interval
$[9k-4]$. Put
\[
 q=\lceil k/4\rceil,\quad c=\lceil k/2\rceil,\quad
 a=k-1-2q,\qquad b=k-1-q.
\]
We shall use the relations
\[
 k/4\le a\le k/2-1,\qquad k/2+1\le b<k,\qquad
 b=a+q,\qquad 2b=k+a-1.
\]
Indeed $q\le(k+3)/4$ gives the lower bound on $a$ and, for $k\ge11$,
that on $b$. For $k=10$ we have $a=3$, $b=6$.

In each row of Table~\ref{blocks} the two change points are the
\emph{first} elements of the second and third blocks, respectively.
The row is the residue of the integer modulo $4$.
\begin{table}[htbp]
\centering\caption{Block starts and colors for $k\ge10$.}\label{blocks}

\begin{tabular}{cccc}
\toprule
Row & First change & Second change & Colors in order\\\midrule
$0$ & $4k$ & $4(k+c)$ & $G,B,R$\\
$1$ & $4c+1$ & $4(k+q)+1$ & $R,B,G$\\
$2$ & $4a+2$ & $4(k+a)-2$ & $B,G,R$\\
$3$ & $4b+3$ & $4(k+b)-1$ & $R,G,B$\\\bottomrule
\end{tabular}
\end{table}
The bounds in Table~\ref{pairs} apply to the sum of two elements
of the indicated color. Write $N=9k-4$.
\begin{table}[htbp]
\centering\caption{Bounds on red and blue sums for the coloring in Table~\ref{blocks}.}\label{pairs}

\begin{tabular}{ccc}
\toprule
Rows & Red & Blue\\\midrule
$00$ & $>N$ & $\ge 8k$\\
$01$ & $>4c-3$ & $\ge4(k+c)+1$\\
$02$ & $>N$ & $>4a-2$\\
$03$ & $>4b-1$ & $>N$\\
$11$ & $\le8c-6$ & $\ge8c+2$\\
$12$ & $\ge4(k+a)-1$ & $\le4(k+b)-5$\\
$13$ & $\le4(c+b)-4$ & $\ge4(k+b+c)$\\
$22$ & $>N$ & $\le8a-4$\\
$23$ & $>4c-3$ & $\ge4(k+b)+1$\\
$33$ & $\le8b-2$ & $>N$\\\bottomrule
\end{tabular}
\end{table}
For each pair the target row is the sum of the two indices modulo
$4$. Comparing the bounds with Table~\ref{blocks} excludes the indicated
color in that row whenever the sum is in $[N]$.
For example the red sum in row pair $33$ is at most
$8b-2=4(k+a)-6$, below the first red element of row $2$.
The largest blue sum in row pair $12$ is
$4(k+q)-3+4a-2=4(k+b)-5$. This proves both sum-free conditions.

Let $T$ be a sum of $k$ green elements, with $T\le N$. Each
summand is at least $4$. Since $4(k+q)+1+4(k-1)>N$, no summand
comes from row $1$. Write $i,j$ for the numbers from rows $2,3$.
Then
\[
 T\equiv 2i+3j\pmod4,\qquad
 i(4a-2)+j(4b-1)\le T-4k\le5k-4.
\]
As $3(4b-1)\ge6k+9>5k-4$, we have $j\le2$. If $j$ is even, $T$ is in row $0$ or $2$.
In row $0$ it is at least $4k$. In row $2$ either $i\ge1$ or $j=2$,
so it is at least $4k+4a-2$ since $2(4b-1)\ge4a-2$. In neither case is it green.
Thus a green total requires $j=1$. If $i$ is even, $T$ is in row $3$
and $T\ge4(k+b)-1$, which is blue. If $i\ge3$, the excess is at least
\[
       3(4a-2)+(4b-1)=12a+4b-7\ge5k-3,
\]
again impossible. Hence $i=j=1$, as required.

The sum
\[
 W=(4a+2)+(4b+3)+4(k-2)=4k+4(a+b)-3
\]
is green in row $1$. Indeed $a+b=2a+q\ge q+1$, and
$W=12k-11-12q\le9k-11\le\Sval-1$. This proves both assertions
after restriction to $[\Sval]$.

For $2\le k\le9$ use the words in Table~\ref{short}, indexed from $1$. Each
has length $\Sval$. The initial digit in each line is $k$.
\begin{table}[htbp]
\centering\caption{Witness colorings of $[\Sval]$ for $2\le k\le9$.}\label{short}
\scriptsize\begin{minipage}{0.94\linewidth}
\begin{verbatim}
2  RGRBRBRGRGRGRB
3  RBBRGGRGBBGRGGRBBRGRBBR
4  RGRBBBBRGRGGGGRGRBBBBRGRGRGRBBBB
5  RBRGRGRGRGBGGGBGGGBBGRBRGRGRBRGRBRGRBRGRB
6  RBRGBBRGBGRGBGRBGGRBGGBRGGBRGBGRGBGRBBGRBRGRBRGBB
7  RBRGRBRGRGRGRGRGBGGGBGGGBGGBBGGRBRGRGRGRGRBRGRBRGRBRGRBRGRB
8  RBRGRBRGBBRGBBRGBGRGBGGGBGGRBGGBBGGBRGGBGGGBGRGBGRBBGRBBGRBRGRBRGRBR
9  RBRGRBRGRBRGRGRGRGRGRGBGGGBGGGBGGGBBGGBBGGBRGRGRGRGRGRGRBRGRBRGRBRGRBRGRBRGRB
\end{verbatim}
\end{minipage}
\end{table}
For each of red and blue inspect all pairs $x\le y$ of that color
with $x+y\le\Sval$. None has sum of the same color. To check green,
start with the empty tuple of sum $s=0$ and extend any tuple of length
$h<k$ by each green $v$ at least its last entry (at least $1$ for the
empty tuple) for which $s+(k-h)v\le\Sval$. Every sorted tuple of interest
occurs exactly once since later entries are at least $v$. At length
$k$ retain only tuples with green total. Table~\ref{sol} gives their number,
the least total and the number with fewer than two singleton values.
\begin{table}[htbp]
\centering\caption{Green solutions up to permutation for the words in Table~\ref{short}.}\label{sol}

\begin{tabular}{rrrrr}
\toprule
$k$ & $\Sval$ & Number & Least total & Exceptions\\\midrule
2&14&2&10&0\\
3&23&1&19&0\\
4&32&3&25&0\\
5&41&15&31&0\\
6&49&4&43&0\\
7&59&11&49&0\\
8&68&1&65&0\\
9&77&11&67&0\\\bottomrule
\end{tabular}
\end{table}
The last column of Table~\ref{sol} vanishes, and each least total is below $\Sval$.
The supplement checks the assertion in two ways. The first is the
enumeration just described. The second uses the fact that every
integer $r\ge2$ is a sum of twos and threes. Thus a multiset
has at most one value of multiplicity one if and only if it can be
partitioned into pairs and triples of equal terms with at most one
term left over. To test this condition, let $F_h$ consist of the
sums of $h$ green terms grouped entirely into such pairs and triples.
Put $F_0=\{0\}$ and $F_h=\varnothing$ for $h<0$. Then, for $h\ge1$,
\[
  F_h=(F_{h-2}+\{2x:x\in G\})\cup(F_{h-3}+\{3x:x\in G\}).
\]
It suffices to check that $G$ is disjoint from $F_k\cup(F_{k-1}+G)$.
All sums above $\Sval$ may be discarded, since the terms are positive.
\end{proof}

\subsection{A bound on the largest multiplicity}
\begin{lemma}\label{heavy}
Let $r=2$ and $k\bmod11\in\{6,7,8,9\}$, or let $r=3$ and
$k\bmod11\in\{8,9\}$. There is a coloring of $[\Sval]$
with sum-free red and blue classes and no green solution of
\[
                   x_1+\cdots+x_r+(k-r)z=t.
\]
Its restriction to $[\Sval-1]$ has a green solution of the full
$k$-term equation.
\end{lemma}
\begin{proof}
Use the following residue classes modulo $11$.
\[
 R=\{\pm1,\pm3\},\qquad B=\{\pm2,\pm5\},\qquad G=\{0,\pm4\}.
\]
Direct addition gives $(R+R)\cap R=(B+B)\cap B=\varnothing$ in
$\mathbb Z/11\mathbb Z$. The least positive green integer is $4$.

Suppose first that $z\ge11$. Then $t\ge 11k-7r$.
For $r=2$ this exceeds $9k-4$ since $k\ge6$. For $r=3$ it exceeds
$9k-4$ if $k\ge9$. When $r=3$ and $k=8$, the only possible totals
in range are $67$ and $68$, of residues $1$ and $2$, respectively.
Neither is green.

It follows that $z=4$ or $7$. Multiplying all residues by the inverse
of $4$ sends $G$ to $\{0,\pm1\}$ and $z$ to $\pm1$. Thus
$\pm(k-r)$ would lie in the image of $[-r-1,r+1]$ modulo $11$.
For $r=2$ the possible residues of $k-2$ are $4,5,6,7$.
For $r=3$ those of $k-3$ are $5,6$. Both cases are impossible.

Finally let $v=\lfloor(k\bmod11)/2\rfloor$. Take $v$ copies of $7$
and $k-v$ copies of $4$. Their sum is green, since after scaling
its residue is $k-2v\equiv0$ or $1$ modulo $11$. The sum is
$4k+3v\le4k+12\le9k-6\le\Sval-1$.
\end{proof}

\begin{proof}[Proof of Theorem~\ref{sharp}]
Apply Lemma~\ref{single} on the interval appropriate to the
hypothesis. At least one test in $\mathcal F$ must detect the
coloring. In a solution of a test with partition $\lambda$ the
multiplicity of a summand value $v$ is
$\sum_{i:x_i=v}\lambda_i$. Two distinct values of multiplicity one
therefore require two distinct parts equal to one. This argument also
applies to $k=2$.

A sum with at least $k-r$ copies of one value can always be written
in the form of Lemma~\ref{heavy}, since some of the $x_i$ may equal
$z$. The case $r=3$ proves the second assertion.

With at most three parts and $k\ge3$, the only partition having two
unit parts is $(k-2,1,1)$. Lemma~\ref{heavy} with $r=2$ excludes
this test alone on the four stated progressions. Theorem~\ref{main}
supplies the matching pair. For $k=3$ the second equation in
\eqref{pat} is absent. For $k=4$ its partition $(3,1)$ is obtained
by identifying variables in $(2,1,1)$, and for $k=5$ the two
partitions coincide. Hence a single test suffices in these three cases.
\end{proof}

\section{Affine obstructions and further questions}

The construction of Section~\ref{lower} explains the loss of one unit
when $5\mid k-1$. There is also a necessary divisibility condition on
any fixed set of affine forms giving the corresponding upper bound.

Call a finite set of rational affine forms in $k$ an \emph{obstruction}
if every coloring of the forms contains a red or blue Schur identity
or a green identity of the form \eqref{pat}. Equality is understood as
an identity of polynomials in $k$. The forms used in an identity may
be repeated.

\begin{prop}
Suppose an obstruction takes integer values in $[9k-5]$ for infinitely
many positive integers $k$. The least common denominator of its slopes
is divisible by $5$. Moreover, there is such an obstruction with least
common denominator $5$.
\end{prop}
\begin{proof}
Let $Q$ be the least common denominator and choose a permissible
$k_0\ge6$. For each form $ak+b$, the inequalities
$1\le ak+b\le9k-5$ along an unbounded sequence imply $0\le a\le9$.
At $k=k_0+hQ$, $h\ge0$ integral, the value increases by the integer
$ahQ\in[0,9hQ]$. All values therefore remain in $[9k-5]$ and
$\Sval\le9k-5$ throughout this progression. If $5\nmid Q$, the
progression meets every residue class modulo $5$, contrary to
Proposition~\ref{opt} and the resulting lower bound.

To prove the converse assertion, take the 444 formal vertices of Lemma~\ref{excseed}
and adjoin $45m+4$, where $m=(k-1)/5$. The certificate for the
444 vertices forces one of the provisional patterns up to exchange
even for colorings of the formal vertices themselves. Every summand
in the last two rows of Table~\ref{extend} has the form $au+b$
with $|b|\le9$ and is present in the tested set. In type 4 all
these offsets are multiples of four, so both provisional phases
give the same required colors. The sums are identities in $k$.
Thus this is a fixed obstruction for $m\ge3$, with slope denominator
five since it includes $m$ and every form is integral affine in $m$.
\end{proof}

This argument concerns only fixed affine obstructions.
For $k\ge6$ with $k\bmod11\notin\{6,7,8,9\}$, determine when the
single equation $x+y+(k-2)z=t$ in green gives the correct threshold.
For those $k$, does it also give exactly the extremal colorings?
A different problem is to classify the valid colorings of $[\Sval-2]$.

\appendix
\section{An obstruction on a longer interval}\label{longer}

Lemma~\ref{single} is adapted to the two consecutive lengths in
Theorem~\ref{sharp}. If only the first assertion of that theorem
is at issue, a different choice of cutoffs gives an obstruction on
an interval of length $\frac{28}{3}k+O(1)$. In particular, for a
family in which no partition has two unit parts, the least length
forcing a violation exceeds $28\lfloor(k-1)/3\rfloor-5$ for $k\ge4$.

\begin{lemma}\label{long}
Let $k\ge4$, $\ell=\lfloor(k-1)/3\rfloor$ and $N=28\ell-5$.
There is a coloring of $[N]$ with sum-free red and blue classes in which
every sum of $k$ green terms with green total contains at least two
distinct values of multiplicity one.
\end{lemma}
\begin{proof}
In Table~\ref{longblocks} the row is the residue modulo four. Cutoffs belong to the interval on
their left.
\begin{table}[htbp]
\centering\caption{The coloring of $[28\ell-5]$ by residue modulo four.}\label{longblocks}

\begin{tabular}{ccc}
\toprule
Row & Cutoffs & Colors from left to right\\\midrule
0 & $12\ell,\ 15\ell$ & $G,B,R$\\
1 & $5\ell,\ 16\ell$ & $R,B,G$\\
2 & $4\ell,\ 16\ell$ & $B,G,R$\\
3 & $8\ell,\ 20\ell$ & $R,G,B$\\\bottomrule
\end{tabular}
\end{table}
In Table~\ref{longpairs} $ij$ denotes rows $i$ and $j$.
Entries bound the sum divided by $\ell$. Each bound excludes the
specified color in the target row, or places the sum above $N$.
\begin{table}[htbp]
\centering\caption{Bounds on monochromatic sums divided by $\ell$ for Table~\ref{longblocks}.}\label{longpairs}
\small
\begin{tabular}{c|cccccccccc}
Pair&00&01&02&03&11&12&13&22&23&33\\\hline
Red&$>30$&$>15$&$>31$&$>15$&$\le10$&$>16$&$\le13$&$>32$&$>16$&$\le16$\\
Blue&$>24$&$>17$&$>12$&$>32$&$>10$&$\le20$&$>25$&$\le8$&$>20$&$>40$
\end{tabular}
\end{table}
To illustrate the entries, a red summand from row $1$ is at most
$5\ell$ and a red summand from row $3$ is at most $8\ell$. Their
sum is at most $13\ell$ in row $0$, whose red part begins above
$15\ell$. For the same pair of rows a blue sum exceeds $25\ell$,
whereas the blue part of row $0$ ends at $15\ell$.

For a green sum in $[N]$ subtract 4 from each summand. All excesses
are nonnegative and their sum is at most
\[
 28\ell-5-4k\le16\ell-9.
\]
The minimum excesses in rows 1, 2 and 3 are bounded below by
$16\ell-3$, $4\ell-2$ and $8\ell-1$, respectively, by the residues
of the first available integers. Thus row 1 is absent. There are at most
three terms outside row 0, at most one from row 3, and a row 3 term
cannot accompany two row 2 terms.

If all terms lie in row 0, their sum exceeds $12\ell$ in row 0.
With one or more row 2 terms and all other terms in row 0, the sum is in row 0 or 2 and
is at least $4k+4\ell-2>16\ell$. With just one row 3 term outside
row 0 the sum exceeds $20\ell$ in row 3. None of these totals is green.
The only remaining case has exactly one term from each of rows 2 and 3.
They are distinct and each occurs once.
\end{proof}

The construction of Lemma~\ref{heavy} also extends beyond the
threshold. For the indicated residue classes and $r\in\{2,3\}$,
it excludes $x_1+\cdots+x_r+(k-r)z=t$ in green up to $11k-7r-1$,
since the least possible total with $z\ge11$ is $11k-7r$ and the
argument for $z<11$ is independent of the interval length.

\clearpage
\section*{Data and code availability}
The electronic supplement includes the proof files, verification programs,
the manuscript source and all $846$ colorings for $k=6$.
Run the following commands separately from the root of the extracted archive.

\paragraph{Classification.}
\texttt{python3 core.py} checks the eleven classification certificates,
the forward steps of Lemma~\ref{forward}, the propagation in Lemma~\ref{excind}, and the enumeration for $k=2$.
It does not check the witnesses for Theorem~\ref{sharp}.

\paragraph{Full verification.}
\texttt{python3 verify.py} checks the file manifest, replays all
seventeen certificates and reconstructs their input clauses by a second
implementation. It also checks the $49$ trials of Lemma~\ref{excind}
and the words and counts of Lemma~\ref{single} against \texttt{main.tex}.
Both commands use only the Python standard library.
The optional flag \texttt{--z3} for \texttt{verify.py} adds checks of
the inductions and the arithmetic bounds of Section~\ref{optimality}.

\noindent\textbf{Declaration of AI Use:} During the research process, ChatGPT and Codex (OpenAI) were used solely to assist with software development and testing, and with the linguistic revision of the manuscript in English. All mathematical proofs, theoretical arguments, and conclusions presented in this paper were independently developed, verified, and validated by the authors, who assume full responsibility for the entire content of the manuscript.

\raggedright


\begin{thebibliography}{9}
\setlength{\itemsep}{2pt}\setlength{\parskip}{0pt}
\bibitem{AS} T. Ahmed and D. Schaal, On generalized Schur numbers, \emph{Exp. Math.} \textbf{25} (2016), 213--218. \href{https://doi.org/10.1080/10586458.2015.1070776}{doi:10.1080/10586458.2015.1070776}.
\bibitem{A} F. Arevalo, Eleven new generalized Schur numbers, the first since 2016, online computational note, 7 August 2026, Sections 5--6. \url{https://fabianarevalo.com/generalized-schur}.
\bibitem{B} L. Boza, J. M. Mar\'in, M. P. Revuelta and M. I. Sanz, 3-color Schur numbers, \emph{Discrete Appl. Math.} \textbf{263} (2019), 59--68. \href{https://doi.org/10.1016/j.dam.2018.06.030}{doi:10.1016/j.dam.2018.06.030}.
\bibitem{CDW} Y. Chang, J. A. De Loera and W. J. Wesley, Rado numbers and SAT computations, in \emph{Proc. ISSAC 2022}, 333--342. \href{https://doi.org/10.1145/3476446.3535494}{doi:10.1145/3476446.3535494}.
\bibitem{H} M. J. H. Heule, Schur number five, in \emph{Proceedings of the Thirty-Second AAAI Conference on Artificial Intelligence} (2018), 6598--6606. \href{https://doi.org/10.1609/aaai.v32i1.12209}{doi:10.1609/aaai.v32i1.12209}.
\bibitem{KS} A. Khamseh and M. H. Safareh, The three-color generalized Schur number of $x+(k-1)y=z$: A proof for all $k$ from a critical set of 33 polynomials, preprint (2026), \href{https://arxiv.org/abs/2611.01714}{arXiv:2611.01714}.
\bibitem{RS} A. Robertson and D. Schaal, Off-diagonal generalized Schur numbers, \emph{Adv. Appl. Math.} \textbf{26} (2001), 252--257. \href{https://doi.org/10.1006/aama.2000.0718}{doi:10.1006/aama.2000.0718}.
\bibitem{SM} Y. Song and Y. Mao, On two conjectures for generalized off-diagonal Schur numbers, preprint (2026), \href{https://arxiv.org/abs/2604.11030}{arXiv:2604.11030}.
\end{thebibliography}
\end{document}